\documentclass[11pt,a4paper]{article}
\usepackage[margin=25mm]{geometry}
\usepackage[T1]{fontenc}
\usepackage{lmodern}
\usepackage{amsmath,amssymb,amsthm,mathtools}
\usepackage{tikz}
\usepackage{authblk}
\usepackage{microtype}
\usepackage{enumitem}
\usepackage[numbers,sort&compress]{natbib}
\usepackage[colorlinks=true,linkcolor=blue,citecolor=blue,urlcolor=blue]{hyperref}

\newtheorem{theorem}{Theorem}[section]
\newtheorem{lemma}[theorem]{Lemma}
\newtheorem{corollary}[theorem]{Corollary}
\newtheorem{proposition}[theorem]{Proposition}
\theoremstyle{definition}
\newtheorem{definition}{Definition}[section]
\theoremstyle{remark}
\newtheorem*{remark}{Remark}

\numberwithin{equation}{section}
\newcommand{\Cclass}{\mathcal C_{n,k,d}}
\newcommand{\Pclass}{\mathcal P_{n,k,d}}
\newcommand{\Mclass}{\mathcal M_{n,m,d}}
\setlist[enumerate]{itemsep=3pt,topsep=5pt}
\begin{document}
	
	\title{\bfseries Extremal problems for feasible and weakly feasible parameters in graphs of large minimum degree
		\thanks{Leilei Zhang's work was supported by the National Natural Science Foundation of China (Grant Nos. 12601664, 12571365), JSPS KAKENHI (Grant No.~25KF0036), the Hubei Provincial Natural Science Foundation of China (Grant No.~2025AFB309), the China Postdoctoral Science Foundation Grant (No.~2025M773113), and the Fundamental Research Funds for the Central Universities, Central China Normal University (Grant No.~CCNU24XJ026).}}
	\author[1]{\bfseries Changlong Shen\thanks{Email: clshen2019@foxmail.com}}
	\author[2]{\bfseries Leilei Zhang\thanks{Email: mathdzhang@163.com}}
	\affil[1]{\small School of Mathematics and Statistics, Changsha University of Science and Technology, Changsha, China}
	\affil[2]{\small Faculty of Environment and Information Sciences, Yokohama National University, Yokohama, Japan}
	\date{}
	\maketitle
	\vspace{-2.71828em}	
	\begin{abstract}
		Kelmans operations preserve or increase the values of many graph parameters. This makes them useful in studying extremal problems. In 2025, Ai, Lei, Ning, and Shi used this monotonicity to define weakly feasible parameters. This class includes the number of edges, the $A_\alpha$-spectral radius, the counts of $k$-cliques and stars of a given size, the second Zagreb index, and the largest root of the matching polynomial. For graphs of fixed order, they determined the maximum of each weakly feasible parameter in three cases involving $2$-connected graphs with bounded circumference, connected graphs with bounded longest-path order, and connected graphs with bounded matching number.  However, some extremal graphs have minimum degree as low as $1$ or $2$. We therefore study the same three problems for graph with a large minimum degree. We also consider feasible parameters and, in each case, determine the maximum and characterize all extremal graphs.
		
		As applications of our main theorems, we extend the Hamiltonicity and traceability results of Liu, Ning, and Wang to arbitrary upper bounds on circumference and longest-path order, respectively. For $P_k$-free graphs, we determine the maximum degree power sum at every order and give the exact uniqueness threshold sought by Ai, He, Liu, and Ning. We solve the path case of Nikiforov’s Problem 24 by determining the maximum $A_\alpha$-spectral radius of $P_k$-free graphs. We also give sharp adjacency and signless Laplacian spectral thresholds for long cycles, answering a question of Li and Ning.
	\end{abstract}
	
	
	\section{Introduction}\label{sec1}
	
	All graphs are finite, simple, and undirected. We use the terminology of West~\cite{West}. For a graph $G$, let $e(G)$, $\delta(G)$, $\alpha(G)$, and $\nu(G)$ denote its size, minimum degree, independence number, and matching number, respectively. Let $N_G(v)$ be the neighborhood of a vertex $v$, let $N_G[v]=N_G(v)\cup\{v\}$, and let $d_G(v)=|N_G(v)|$. For $X\subseteq V(G)$, let $G[X]$ be the graph induced by $X$. The length of a path or a cycle is its number of edges. Let $P_k$ be the path on $k$ vertices, and let $c(G)$ be the circumference of $G$, with $c(G)=0$ for an acyclic graph. An $H$-free graph contains no copy of $H$ as a subgraph. For disjoint graphs $G$ and $H$, let $G\vee H$ be their join. Write $jH$ for the disjoint union of $j$ copies of $H$.
	
	For convenience, we first define a class of graphs that plays an important role in our paper. For integers $n\ge k$ and $1\le s\le\lfloor(k-1)/2\rfloor$, let
	\begin{equation}\label{eq1}
		W_{n,k,s}=K_s\vee\bigl((n-k+s)K_1\cup K_{k-2s}\bigr).
	\end{equation}
	We call these graphs \emph{canonical}. Their sizes are $e(W_{n,k,s})=\binom{k-s}{2}+s(n-k+s)$. For $n\ge k\ge5$ and $2\le s\le\lfloor(k-1)/2\rfloor$, the graph $W_{n,k,s}$ is $2$-connected, has minimum degree $s$, and has circumference $k-1$.

	
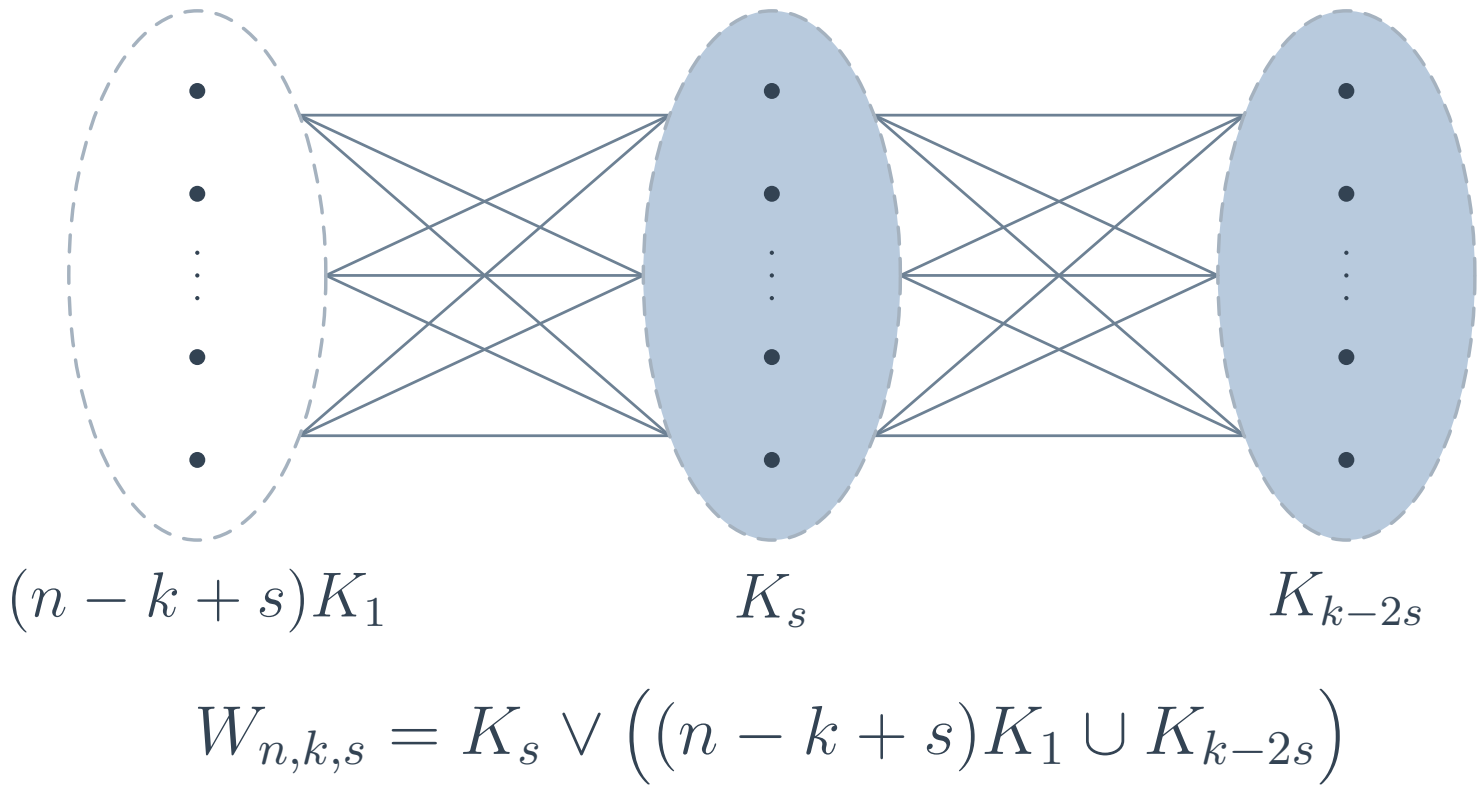
\begin{figure}[htbp]
		\centering
		\definecolor{ink}{HTML}{334353}
		\definecolor{cliquefill}{HTML}{B8CADD}
		\definecolor{border}{HTML}{A5B2BF}
		\definecolor{joinink}{HTML}{6D8194}
		\begin{tikzpicture}[
			x=1cm,y=1cm,
			line cap=round,line join=round,
			every node/.style={text=ink},
			region/.style={draw=border,line width=.65pt,
				dash pattern=on 3.2pt off 2.7pt},
			join edge/.style={draw=joinink,line width=.52pt},
			vertex/.style={circle,draw=none,fill=ink,minimum size=3pt,
				inner sep=0pt,outer sep=0pt},
			part label/.style={font=\fontsize{12}{14}\selectfont}
			]
			\path[fill=white] (-3.80,0) ellipse[x radius=.85,y radius=1.75];
			\path[fill=cliquefill] (0,0) ellipse[x radius=.85,y radius=1.75];
			\path[fill=cliquefill] (3.80,0) ellipse[x radius=.85,y radius=1.75];
			
			\foreach \L/\R in {-3.80/0,0/3.80}{
				\foreach \u in {-1.06,0,1.06}{
					\foreach \v in {-1.06,0,1.06}{
						\draw[join edge]
						({\L+.85*sqrt(1-(\u/1.75)^2)},\u)
						-- ({\R-.85*sqrt(1-(\v/1.75)^2)},\v);
					}
				}
			}
			
			\foreach \x in {-3.80,0,3.80}{
				\draw[region] (\x,0) ellipse[x radius=.85,y radius=1.75];
			}
			
			\foreach \x in {-3.80,0,3.80}{
				\foreach \y in {-1.22,-.54,.54,1.22}{
					\node[vertex] at (\x,\y) {};
				}
				\foreach \y in {-.15,0,.15}{
					\fill[ink] (\x,\y) circle[radius=.40pt];
				}
			}
			
			\node[part label] at (-3.80,-2.15) {$(n-k+s)K_1$};
			\node[part label] at (0,-2.15) {$K_s$};
			\node[part label] at (3.80,-2.15) {$K_{k-2s}$};
			\node[font=\fontsize{13}{16}\selectfont] at (0,-3.05)
			{$W_{n,k,s}=K_s\vee\bigl((n-k+s)K_1\cup K_{k-2s}\bigr)$};
		\end{tikzpicture}
	\end{figure}

	Determining the maximum number of edges in a graph with prescribed order and circumference is a classical problem in extremal graph theory. In 1959, Erd\H{o}s and Gallai studied this problem and established the following bound.
	
	\begin{theorem}[{Erd\H{o}s and Gallai~\cite{ErdosGallai}}]\label{thm1}
		Let $G$ be a graph of order $n$ and circumference $c\ge3$. Then
		$$e(G)\le\frac{c(n-1)}2.$$
	\end{theorem}
	
	The bound in Theorem~\ref{thm1} is sharp when $c-1$ divides $n-1$, as shown by $K_1\vee\bigl(\frac{n-1}{c-1}K_{c-1}\bigr)$. When $n>c$, this construction has a cut vertex. It is therefore natural to ask for the maximum size under a $2$-connectivity assumption. In 1976, Woodall~\cite{Woodall} proposed the following conjecture. Several proofs and extensions have since been obtained~\cite{AiLeiNingShi,Kopylov,FanLvWang,Luo,NingPeng}.

	\begin{theorem}\label{thm2}
		Let $n-1\ge c\ge4$. The maximum size of a $2$-connected graph of order $n$ and circumference $c$ is 
		$\max\{e(W_{n,c+1,2}),e(W_{n,c+1,\lfloor c/2\rfloor})\}$.
	\end{theorem} 
	
	Since one of these constructions has minimum degree $2$, Woodall~\cite{Woodall} considered the minimum degree as an additional parameter and proposed the following conjecture in the same paper.
	
	\begin{theorem} \label{thm3}
		Let $n,c,d$ be integers with $n-1\ge c\ge2d\ge4$. The maximum size of a $2$-connected graph of order $n$, circumference $c$, and minimum degree at least $d$ is $\max\bigl\{e(W_{n,c+1,d}),e(W_{n,c+1,\lfloor c/2\rfloor})\bigr\}.$
	\end{theorem}
	Kopylov~\cite{Kopylov} proved Theorem~\ref{thm2} in 1977 and noted that a modification of his proof yields the minimum-degree version. Fan, Lv, and Wang~\cite{FanLvWang} later obtained another proof of the case $d=2$.  The full minimum-degree bound also follows from the clique theorem of Ning and Peng~\cite{NingPeng}, which extends Luo's result~\cite{Luo}.
	
	There are corresponding results for paths. Erd\H{o}s and Gallai~\cite{ErdosGallai} proved that an $n$-vertex $P_k$-free graph has at most $(k-2)n/2$ edges. Under connectedness, Kopylov~\cite{Kopylov} obtained the maximum, and Balister, Gy\H{o}ri, Lehel, and Schelp~\cite{Balister} independently proved the bound and determined its equality cases. For $n\ge k\ge4$, the two candidates are $W_{n,k-1,1}$ and $W_{n,k-1,\lfloor k/2\rfloor-1}$. More generally, the longest paths in $W_{n,k-1,s}$ have $k-1$ vertices whenever $1\le s\le\lfloor k/2\rfloor-1$. For versions with an additional minimum-degree condition, see Ning and Peng~\cite{NingPeng} for edge and clique counts, and Liu and Zhang~\cite{LiuZhang} for complete multipartite subgraph counts. Erd\H{o}s and Gallai~\cite{ErdosGallai} also determined the maximum size of a graph with given order and matching number. Duan, Ning, Peng, Wang, and Yang~\cite{DuanNingPengWangYang} obtained the corresponding clique bounds with a minimum-degree condition, and Liu and Zhang~\cite{LiuZhang} extended these bounds to complete multipartite subgraph counts. Stability versions of several long-cycle and long-path theorems appear in~\cite{FKV,FKLV,FKLStability,FKLCliques,MaNing,NingYuan}.
	
	The graphs $W_{n,k,s}$ frequently arise in extremal problems concerning circumference, detour order and matching number. This leads to an interesting question: which graph parameters attain their maximum on a graph in this family when the order is fixed and either the circumference or the matching number is bounded? Ai, Lei, Ning, and Shi~\cite{AiLeiNingShi} introduced feasible and weakly feasible graph parameters. They showed that the maximum of a feasible parameter is attained on some
	$W_{n,k,s}$ for $2$-connected graphs with circumference less than $k$, and on some $W_{n,k-1,s}$ for connected $P_k$-free graphs. 	For connected graphs with matching number at most $m$ and $n\ge2m+2$, the corresponding family consists of the graphs $W_{n,2m+1,s}$.  However, the minimum degree may decrease under the Kelmans operations used in their proofs. Thus some of their extremal graphs may have minimum degree as low as \(1\) or \(2\).
	
	Very recently, Liu, Ning, and Wang~\cite{LiuNingWang} first imposed a minimum-degree lower bound for non-Hamiltonian and non-traceable graphs. Their use algorithms move edges out of a prescribed vertex set and then concentrate its neighborhoods. In the present paper,  we reverse a suitable vertex-deletion order and place the remaining set $T$ first. In the resulting order, each vertex outside $T$ has at most $q$ neighbors that precede it. We use this bound in two steps. First, we use Kelmans operations to make the vertices outside $T$ independent. We then move their neighbors into a common set of $q$ vertices in $T$. This gives a spanning subgraph of a canonical graph with minimum degree $q$. The last vertex in the order has degree at most $q$ in the original graph, so the canonical graph satisfies the prescribed lower bound on the minimum degree. With this lower bound, we obtain extremal results for $2$-connected graphs with bounded circumference and connected graphs with bounded longest-path order. Our matching result applies to both connected and disconnected graphs. 
	
	\subsection{Main results}
	
	We first recall the terminology and operations used in these definitions. A graph parameter is a real-valued isomorphism invariant of finite simple graphs. For distinct $x,y\in V(G)$, the \emph{Kelmans operation} from $x$ to $y$ replaces $xv$ by $yv$ for each $v\in N_G(x)\setminus N_G[y]$. Here we follow Liu, Ning, and Wang~\cite{LiuNingWang} in defining feasibility for arbitrary graphs. Denote the resulting graph by $G[x\to y]$. For a set $F$ of missing edges of $G$, let $G+F$ be the graph obtained by adding those edges.
	
	\begin{definition}\label{def1}
		A graph parameter $\Phi$ is \emph{weakly feasible} if the following hold for every graph $G$.
		\begin{enumerate}[label=(W\arabic*)]
			\item $\Phi(G+F)\ge\Phi(G)$ whenever $G+F$ is connected.
			\item $\Phi(G[x\to y])\ge\Phi(G)$ for every ordered pair of distinct vertices $x,y\in V(G)$.
		\end{enumerate}
		It is \emph{feasible} if it is weakly feasible and the inequality in (W1) is strict whenever $F\ne\varnothing$.
	\end{definition}
	
	For convenience, we define the following three classes of graphs.
	
	\begin{definition}\label{def2}
		We use the following three graph classes and parameter ranges. In each case, all parameters are integers and $t=\lfloor(\ell-1)/2\rfloor$.
		\begin{enumerate}[label=(\roman*),ref=(\roman*)]
			\item\label{case1} For $n\ge k\ge5$ and $2\le d\le\lfloor(k-1)/2\rfloor$, let $\mathcal G=\Cclass$ be the class of $2$-connected graphs $G$ of order $n$ with $\delta(G)\ge d$ and $c(G)<k$. Put $\ell=k$.
			\item\label{case2} For $n\ge k\ge4$ and $1\le d\le\lfloor k/2\rfloor-1$, let $\mathcal G=\Pclass$ be the class of connected $P_k$-free graphs of order $n$ and minimum degree at least $d$. Put $\ell=k-1$.
			\item\label{case3} For $n\ge2m+2$ and $1\le d\le m$, let $\mathcal G=\Mclass$ be the class of graphs $G$ of order $n$ with $\delta(G)\ge d$ and $\nu(G)\le m$. Put $\ell=2m+1$.
		\end{enumerate}
	\end{definition}
	
	Our main results are as follows.
	
	\begin{theorem}\label{thm4}
		Let $\Phi$ be feasible, and let $\mathcal G$ and its parameters be as in Definition~\ref{def2}. Then
		\begin{equation}\label{eq2}
			\max_{G\in\mathcal G}\Phi(G)=\max_{d\le s\le t}\Phi(W_{n,\ell,s}).
		\end{equation}
		The extremal graphs are precisely the canonical graphs $W_{n,\ell,s}$ attaining the maximum on the right.
	\end{theorem}
	
	A \emph{connected compression} is a sequence of edge additions and Kelmans operations in which every graph is connected. The minimum-degree and forbidden-subgraph conditions specify the starting and terminal classes. A sequence is \emph{$\Phi$-preserving} if each step preserves $\Phi$.
	
	\begin{theorem}\label{thm5}
		Let $\Phi$ be weakly feasible, and let $\mathcal G$ and its parameters be as in Definition~\ref{def2}. Then
		\begin{equation}\label{eq3}
			\max_{G\in\mathcal G}\Phi(G)=\max_{d\le s\le t}\Phi(W_{n,\ell,s}).
		\end{equation}
		In the cycle and path cases, a graph $G\in\mathcal G$ is extremal if and only if it admits a $\Phi$-preserving connected compression to a maximizing canonical graph. In the matching case, a graph $G\in\mathcal G$ is extremal if and only if it admits a $\Phi$-preserving sequence of Kelmans operations followed by the addition of a possibly empty set of edges to obtain a maximizing canonical graph.
	\end{theorem}
	
	The following example shows how a $\Phi$-preserving connected compression relates an extremal graph outside the canonical family to a canonical extremal graph.  Let $G=K_1\vee(K_3\cup 2K_2)$, and let $a$ be its universal vertex. Every path meets at most two components of $G-a$, so it has at most $3+2+1=6$ vertices. Thus $G\in\mathcal P_{8,7,2}$.  The graph $G$ lies outside the canonical family, since it has minimum degree $2$ and only one universal vertex.	Choose $b$ in the triangle and label the edges of the two copies of $K_2$ by $u_1v_1$ and $u_2v_2$. For $i=1,2$, the Kelmans operation $u_i\to b$ replaces $u_iv_i$ by $bv_i$. Then add $bu_1$ and $bu_2$ to obtain $W_{8,6,2}$. The vertex $a$ remains universal throughout, so the compression is connected. The four vertices $u_i,v_i$ always have degree at most $2$, so $a$ and the original triangle form the unique $K_4$ at each step. Thus the compression preserves the $K_4$ count, which equals $1$.
	
	This paper is organized as follows. In section~\ref{sec2} discusses applications to edges, convex degree sums, the second Zagreb index, adjacency and $A_\alpha$ spectral radii, $p$-spectral radii, maximum matching roots, cliques, and stars. Section~\ref{sec3} states and proves the main lemmas. 
	
	\section{Applications}\label{sec2}
	
	Throughout this section, $\mathcal G$, $n$, $\ell$, $d$, and $t$ are as in Definition~\ref{def2}. Thus the formulas apply to the matching problem with $\ell=2m+1$ and $t=m$. We use $\binom{a}{b}=0$ for integers $a\ge0$ and $b<0$ or $b>a$. A sequence with nondecreasing successive differences is discretely convex. It attains its maximum at an endpoint, and if an interior term is maximal, the sequence is constant. To see the latter assertion, compare the average successive differences to the left and to the right of the interior term. The left average is at least zero, the right average is at most zero, and every difference on the left is at most every difference on the right.
	
	\subsection{The \texorpdfstring{$A_\alpha$}{A-alpha} spectral radius}
	
	Let $A(G)$ and $D(G)$ be the adjacency matrix and the diagonal degree matrix of $G$. Nikiforov~\cite{NikiforovAalpha} introduced $A_\alpha(G)=\alpha D(G)+(1-\alpha)A(G)$. Let \(\rho_\alpha(G)\) denote the spectral radius of \(A_\alpha(G)\). In particular, $\rho_0(G)$ is the adjacency spectral radius and $2\rho_{1/2}(G)$ is the signless Laplacian spectral radius. Liu, Ning, and Wang~\cite{LiuNingWang} proved that $\rho_\alpha$ is feasible for $0\le\alpha<1$.  The adjacency and signless Laplacian cases with $d=2$ for cycles and $d=1$ for paths were established by Ai, Lei Ning and Shi~\cite{AiLeiNingShi}. For $k=n$, the conclusions for all $0\le\alpha<1$ follow from Liu, Ning, and Wang~\cite{LiuNingWang}. Zhang, Wang, and Wang~\cite{ZhangWangWang} studied the adjacency spectral radius of connected graphs with bounded matching number and minimum degree prescribed exactly.
	
	The three parts of $W_{n,\ell,s}$, ordered as the joining clique, the remaining clique, and the independent part, give the quotient matrix $B_\alpha(s)$ of $A_\alpha(W_{n,\ell,s})$. The matrix is irreducible because all three parts are nonempty and $\alpha<1$. Its positive Perron eigenvector lifts to a positive eigenvector of $A_\alpha(W_{n,\ell,s})$. Hence $\rho_\alpha(W_{n,\ell,s})=\rho(B_\alpha(s))$. By Theorem~\ref{thm4}, it suffices to show that every interior index has a strictly smaller spectral radius than the larger endpoint value.
	
	\begin{corollary}\label{cor1}
		Let $0\le\alpha<1$. For $d\le s\le t$, let
		$$
		B_\alpha(s)=
		\begin{pmatrix}
			\alpha n+(1-\alpha)s-1 & (1-\alpha)(\ell-2s) & (1-\alpha)(n-\ell+s)\\
			(1-\alpha)s & \ell-1-(2-\alpha)s & 0\\
			(1-\alpha)s & 0 & \alpha s
		\end{pmatrix}.
		$$
		Then
		\begin{equation}\label{eq4}
			\max_{G\in\mathcal G}\rho_\alpha(G)
			=\max\{\rho(B_\alpha(d)),\rho(B_\alpha(t))\}.
		\end{equation}
		The extremal graphs are precisely $W_{n,\ell,s}$ for $s\in\{d,t\}$ attaining this maximum.
	\end{corollary}
	
	\begin{proof}
		By the preceding theorem, it suffices to compare the spectral radii of $B_\alpha(s)$ for integers $d\le s\le t$. Put $\beta=1-\alpha$ and $R=\max\{\rho(B_\alpha(d)),\rho(B_\alpha(t))\}$. Since $W_{n,\ell,d}$ contains a clique of order $\ell-d$, we have $R\ge\ell-d-1$. For $d\le s\le t$, this gives
		$$
		R-\ell+1+(1+\beta)s\ge\beta s>0
		\qquad\text{and}\qquad
		R-\alpha s\ge\beta s>0,
		$$
		where the second inequality follows from $\ell-d-1\ge\ell-s-1\ge s$.
		
		Eliminating the last two coordinates in the Perron eigenvector equation gives $x=R_s(n,x)$ at $x=\rho(B_\alpha(s))$, where
		\begin{equation}\label{eq5}
			R_s(n,x)=\alpha n+\beta s-1+
			\beta^2\left(
			\frac{s(\ell-2s)}{x-\ell+1+(1+\beta)s}
			+\frac{s(n-\ell+s)}{x-\alpha s}
			\right).
		\end{equation}
		The function $x-R_s(n,x)$ is strictly increasing above the last two diagonal entries of $B_\alpha(s)$. In particular, $R_d(n,R)\le R$ and $R_t(n,R)\le R$.
		
		Set $z=R-\ell+1$. Rearranging \eqref{eq5}, we obtain
		$$
		R_s(n,R)=\alpha n-1+\frac{\alpha\beta s}{1+\beta}
		+\beta^2\left(\ell+\frac{2z}{1+\beta}\right)
		\frac{s}{z+(1+\beta)s}
		+\beta^2\frac{s(n-\ell+s)}{R-\alpha s}.
		$$
		The coefficient of $s/(z+(1+\beta)s)$ is positive, since $z\ge-d$ and $2d\le\ell-1$. If $z\ge0$, this fraction is nondecreasing in $s$, and the last fraction is strictly increasing. Thus $R_s(n,R)<R_t(n,R)$ for $s<t$. If $z<0$, the former fraction is convex in $s$, and the latter is strictly convex, since
		$$
		\frac{d^2}{ds^2}\left(\frac{s(n-\ell+s)}{R-\alpha s}\right)
		=\frac{2R\bigl(R+\alpha(n-\ell)\bigr)}{(R-\alpha s)^3}>0.
		$$
		Hence $R_s(n,R)<\max\{R_d(n,R),R_t(n,R)\}$ for $d<s<t$.
		
		In either case, $R_s(n,R)<R$ for every $d<s<t$. It follows that $\rho(B_\alpha(s))<R$, proving \eqref{eq4} and the equality statement.
	\end{proof}
	
	Nikiforov~\cite[Problem~24]{NikiforovAalpha} asked for the maximum $A_\alpha$ spectral radius of graphs of fixed order forbidding a path  of given order. In 2023, Chen, Liu, and Zhang~\cite{ChenLiuZhang} solved this problem when $0<\alpha<1$ and $n$ is sufficiently large. The following corollary gives a complete solution.
	
	\begin{corollary}\label{cor2}
		Let $n\ge k\ge4$, $0\le\alpha<1$, and $t=\lfloor k/2\rfloor-1$. The maximum of $\rho_\alpha(G)$ over all $P_k$-free graphs $G$ of order $n$ is
		$$
		\max\{k-2,\rho_\alpha(W_{n,k-1,1}),\rho_\alpha(W_{n,k-1,t})\}.
		$$
		The extremal graphs are the graphs $W_{n,k-1,s}$ with $s\in\{1,t\}$ attaining this maximum, together with all $P_k$-free graphs of order $n$ having a $K_{k-1}$ component when the maximum is $k-2$.
	\end{corollary}
	
	\begin{proof}
		Let $H$ be a component of $G$ with $\rho_\alpha(H)=\rho_\alpha(G)$ and let $m=|V(H)|$. If $m\le k-1$, then $\rho_\alpha(H)\le m-1\le k-2$, with equality in the bound by $k-2$ precisely when $H$ is complete of order $k-1$. If $m\ge k$, Corollary~\ref{cor1} with $d=1$ gives
		$$
		\rho_\alpha(H)\le\max_{s\in\{1,t\}}\rho_\alpha(W_{m,k-1,s}).
		$$
		For $m<n$, adding $n-m$ isolated vertices to $W_{m,k-1,s}$ preserves its spectral radius. Joining each new vertex to the joining clique gives $W_{n,k-1,s}$ and strictly increases the spectral radius by feasibility. Thus equality with $m\ge k$ requires $m=n$, and Corollary~\ref{cor1} gives the asserted extremal graphs in this case. The three values in the maximum are attained by the two displayed canonical graphs and $K_{k-1}\cup(n-k+1)K_1$.
	\end{proof}
	
	Li and Ning~\cite{LiNingWoodall} obtained sharp adjacency and signless Laplacian conditions for a cycle of length at least $c+1$ in a $2$-connected graph of minimum degree at least $d$ when $c$ is close to the order $n$. They asked whether sharp spectral conditions could be obtained for smaller $c$, including the range $c\le\gamma n$ for a fixed $\gamma<1$~\cite{LiNingWoodall}.
	
	\begin{corollary}\label{cor3}
		Let $n>c\ge2d\ge4$ and $0\le\alpha<1$. Let
		$$
		R_\alpha=\max\{\rho_\alpha(W_{n,c+1,d}),\rho_\alpha(W_{n,c+1,\lfloor c/2\rfloor})\}.
		$$
		If $G$ is a $2$-connected graph of order $n$ with $\delta(G)\ge d$ and $\rho_\alpha(G)\ge R_\alpha$, then $G$ contains a cycle of length at least $c+1$, unless $G$ is isomorphic to one of the two graphs attaining $R_\alpha$.
	\end{corollary}
	
	\begin{proof}
		Apply Corollary~\ref{cor1} in the cycle case with $k=c+1$. Both comparison graphs have circumference $c$, so the threshold is sharp.
	\end{proof}
	
	The adjacency threshold is $R_0$, and the signless Laplacian threshold is $2R_{1/2}$. For fixed $c,d$ with $d<\lfloor c/2\rfloor$, the second graph gives $R_0$ for all sufficiently large $n$. Indeed, $W_{n,c+1,s}$ is obtained from $K_{s,n-s}$ by adding edges within two cliques of bounded order, so $\rho_0(W_{n,c+1,s})=\sqrt{s(n-s)}+O(1)$.
	\subsection{The \texorpdfstring{$p$}{p}-spectral radius}
	
	For $p\ge1$ and a graph $G$ with at least one vertex, let
	$$
	\lambda_p(G)=\max\left\{2\sum_{uv\in E(G)}x_ux_v
	: x_v\ge0\ \text{for all }v,\ \sum_{v\in V(G)}x_v^p=1\right\}.
	$$
	If $G$ has no vertices, let $\lambda_p(G)=0$. The case $p=2$ is the adjacency spectral radius. The Motzkin--Straus theorem~\cite{MotzkinStraus} gives $\lambda_1(G)=1-1/\omega(G)$ for a graph with at least one vertex, where $\omega(G)$ is its clique number. For more on the $p$-spectral radius, see~\cite{KangNikiforov,KeevashLenzMubayi,NikiforovAnalytic}.
	
	\begin{proposition}\label{prop1}
		The parameter $\lambda_p$ is feasible for $p>1$. For $p=1$, it is weakly feasible and fails the strict edge-addition condition.
	\end{proposition}
	
	\begin{proof}
		For $p\ge1$, the quadratic objective on nonnegative vectors is nondecreasing under edge addition. For $p>1$, Nikiforov's strict subgraph comparison~\cite[Corollary~5.4]{NikiforovAnalytic} gives (W1) with strict inequality for a nonempty addition with connected result.
		
		Let $H=G[u\to v]$ and let $x$ attain $\lambda_p(G)$. Let $y_u=\min\{x_u,x_v\}$, $y_v=\max\{x_u,x_v\}$, and $y_w=x_w$ elsewhere. The norm constraint is unchanged. The objective terms from $uv$ and from common neighbors of $u,v$ have unchanged sum. The difference between the objective for $H$ at $y$ and for $G$ at $x$ is
		$$
		2(y_v-x_u)\sum_{w\in N_G(u)\setminus N_G[v]}x_w
		+2(y_v-x_v)\sum_{w\in N_G(v)\setminus N_G[u]}x_w\ge0.
		$$
		This proves (W2). For $p=1$, adding an edge between the ends of $P_4$ gives $C_4$ and leaves the clique number, hence $\lambda_1$, unchanged.
	\end{proof}
	
	\begin{corollary}\label{cor4}
		For $p>1$, the maximum of $\lambda_p$ over $\mathcal G$ is $\max_{d\le s\le t}\lambda_p(W_{n,\ell,s})$, and the extremal graphs are precisely the canonical graphs attaining it. For each $s$, the value $\lambda_p(W_{n,\ell,s})$ is the maximum of
		$$
		s(s-1)a^2+(\ell-2s)(\ell-2s-1)b^2
		+2s(\ell-2s)ab+2s(n-\ell+s)ac
		$$
		over $a,b,c\ge0$ with $sa^p+(\ell-2s)b^p+(n-\ell+s)c^p=1$.
	\end{corollary}
	
	\begin{proof}
		The extremal statement follows from Theorem~\ref{thm4} and Proposition~\ref{prop1}. Any two vertices in the same part of $W_{n,\ell,s}$ have identical neighborhoods outside the pair. If their coordinates in a maximizing vector differ, replace them by their arithmetic mean. This preserves their total contribution from edges to other vertices and can only increase the contribution from their mutual edge. Strict convexity of $x^p$ decreases the sum of the $p$th powers. Since the objective is positive, rescaling to restore this sum to one gives a strictly higher value. Therefore the vector is constant on each of the three parts. Substitution yields the stated maximum.
	\end{proof}
	
	\subsection{Clique counts}
	
	Let $N_r(G)$ be the number of copies of $K_r$ in $G$. This parameter is weakly feasible~\cite{AiLeiNingShi,LiuNingWang}. In a Kelmans operation $u\to v$, each destroyed clique gives a distinct new clique by replacing $u$ by $v$. Adding edges increases or preserves the count. The value formula below recovers the bounds of Ning and Peng~\cite{NingPeng} for cycles and paths and of Duan et al.~\cite{DuanNingPengWangYang} for matchings.
	
	\begin{corollary}\label{cor5}
		For $r\ge2$, let
		$$
		f_r(s)=\binom{\ell-s}{r}+(n-\ell+s)\binom{s}{r-1},
		\qquad M_r=\max\{f_r(d),f_r(t)\}.
		$$
		Then $\max_{G\in\mathcal G}N_r(G)=M_r$. If $M_r=0$, every graph in $\mathcal G$ is extremal. If $M_r>0$, the extremal graphs are precisely the following.
		\begin{enumerate}[label=(\roman*)]
			\item $W_{n,\ell,s}$ for $s\in\{d,t\}$ with $f_r(s)=M_r$.
			\item If $M_r=\binom{\ell-d}{r}$, every graph in $\mathcal G$ containing $K_{\ell-d}$.
		\end{enumerate}
	\end{corollary}
	
	\begin{proof}
		An $r$-clique of $W_{n,\ell,s}$ either lies in the clique of order $\ell-s$ or includes one independent vertex and $r-1$ vertices of the joining clique. Thus $N_r(W_{n,\ell,s})=f_r(s)$. By Pascal's identity, for $d\le s\le t-2$,
		$$
		\begin{aligned}
			f_r(s+2)-2f_r(s+1)+f_r(s)
			={}&\binom{\ell-s-2}{r-2}+2\binom{s}{r-2}
			+(n-\ell+s+2)\binom{s}{r-3}\ge0 .
		\end{aligned}
		$$
		Discrete convexity and Theorem~\ref{thm5} give the value formula. If $M_r>0$, then $r\le\ell-d$, since $\omega(W_{n,\ell,s})=\ell-s$. If $t\ge d+2$, the term $\binom{\ell-d-2}{r-2}$ makes the second difference at $d$ positive. Thus only endpoints can attain a positive maximum.
		
		Now let $G$ be extremal with $M_r>0$. Take the partition and the Kelmans sequence of Proposition~\ref{prop4}, with terminal graph $G'\subseteq W_{n,\ell,q}$. Then $N_r(G')=N_r(W_{n,\ell,q})=M_r$. If $r\le q+1$, every edge of $W_{n,\ell,q}$ lies in an $r$-clique, so $G'=W_{n,\ell,q}$. Edge counts are preserved, and Proposition~\ref{prop4} gives $G\cong W_{n,\ell,q}$.
		
		If $r>q+1$, every $r$-clique of $G$ lies in $T$, since otherwise the last vertex of the clique outside $T$ would have more than $q$ earlier neighbors. Hence
		$$
		M_r=N_r(G[T])\le\binom{\ell-q}{r}\le\binom{\ell-d}{r}\le M_r.
		$$
		Since $M_r>0$, equality gives $q=d$ and $G[T]\cong K_{\ell-d}$. Conversely, if $M_r=\binom{\ell-d}{r}$, containing $K_{\ell-d}$ suffices to attain $M_r$.
	\end{proof}
	
	\subsection{Convex degree sums and edges}
	
	For a function $f\colon\mathbb Z_{\ge0}\to\mathbb R$, let $\Delta f(j)=f(j+1)-f(j)$ and $\Delta^2 f(j)=\Delta f(j+1)-\Delta f(j)$. We call $f$ discretely convex if $\Delta^2 f(j)\ge0$ for all $j\ge0$. Let $\Phi_f(G)=\sum_{v\in V(G)}f(d_G(v))$. 	For $p\ge1$, take $f(j)=j^p$. Then the maximum of the degree power sum $D_p(G)=\sum_v d_G(v)^p$ is
	$$
	\max_{s\in\{d,t\}}\bigl(s(n-1)^p+(n-\ell+s)s^p+(\ell-2s)(\ell-s-1)^p\bigr),
	$$
	with precisely the maximizing canonical graphs as equality cases. The first Zagreb index is the case $p=2$~\cite{GutmanTrinajstic}. Ai, Lei, Ning, and Shi~\cite{AiLeiNingShi} studied the case $p\ge2$ under the basic connectivity assumptions. Ahlswede and Katona~\cite{AhlswedeKatona} determined the maximum of $\sum_v\binom{d_G(v)}{2}$ for graphs of fixed order and size, which also determines the maximum of $D_2(G)$ under those restrictions. The same convex sum result applies to $f(j)=a^j$ for $a>1$.
	
	\begin{proposition}\label{prop2}
		If $f$ is nondecreasing and discretely convex, then $\Phi_f$ is weakly feasible. It is feasible if and only if $f(1)>f(0)$.
	\end{proposition}
	
	\begin{proof}
		Edge additions increase or preserve $\Phi_f$. In a Kelmans operation $u\to v$, let $a=|N_G(u)\setminus N_G[v]|$, $b=|N_G(v)\setminus N_G[u]|$, and let $c$ be the number of their common neighbors plus one if $uv\in E(G)$. The degrees of $u,v$ change from $(c+a,c+b)$ to $(c,c+a+b)$, and all other degrees are preserved. By convexity,
		$$
		f(c+a+b)-f(c+b)
		=\sum_{j=0}^{a-1}\Delta f(c+b+j)\ge \sum_{j=0}^{a-1}\Delta f(c+j)
		=f(c+a)-f(c).
		$$
		Thus the operation is nondecreasing for $\Phi_f$. If $f(1)>f(0)$ then all differences are positive, which gives strict increase under every nonempty edge addition. If $f(1)=f(0)$, the addition of an edge to $2K_1$ leaves $\Phi_f$ unchanged.
	\end{proof}
	
	\begin{corollary}\label{cor6}
		Let $f$ be nondecreasing and discretely convex, and let
		$$
		F_f(s)=s f(n-1)+(n-\ell+s)f(s)+(\ell-2s)f(\ell-s-1).
		$$
		Then $\max_{G\in\mathcal G}\Phi_f(G)=\max\{F_f(d),F_f(t)\}$. If $f(1)>f(0)$, the extremal graphs are precisely $W_{n,\ell,s}$ for $s\in\{d,t\}$ attaining that maximum.
	\end{corollary}
	
	\begin{proof}
		By the three degree classes of the canonical graphs and Theorem~\ref{thm5}, it suffices to compare $F_f(s)$ for integers $s\in[d,t]$. For $d\le s\le t-2$,
		$$
		\begin{aligned}
			F_f(s+2)-2F_f(s+1)+F_f(s)
			={}&(n-\ell+s+2)\Delta^2 f(s)+2\Delta f(s)\\
			&+(\ell-2s-4)\Delta^2 f(\ell-s-3)
			+4\Delta f(\ell-s-2).
		\end{aligned}
		$$
		All coefficients are nonnegative in this range. Thus $F_f(s)$ is discretely convex. When $f(1)>f(0)$ the differences $\Delta f(j)$ are positive, so the sequence is strictly convex whenever there is an interior index. The equality result follows from feasibility.
	\end{proof}

	For edges, $D_1(G)=2e(G)$, so
	\begin{equation}\label{eq6}
		\max_{G\in\mathcal G}e(G)=
		\max_{s\in\{d,t\}}\left\{\binom{\ell-s}{2}+s(n-\ell+s)\right\}.
	\end{equation}
	For $d<t$, the difference $e(W_{n,\ell,t})-e(W_{n,\ell,d})$ is
	$
	\frac{t-d}{2}\bigl(2n-4\ell+3(d+t)+1\bigr).
	$
	The sign gives the larger endpoint, and both are extremal if the difference is zero. In the matching case, \eqref{eq6} reads
	$$
	\max_{G\in\Mclass}e(G)=
	\max\left\{\binom{2m+1-d}{2}+d(n-2m-1+d),\ 
	\binom{m}{2}+m(n-m)\right\}.
	$$
	
	Ai, He, Liu, and Ning~\cite{AiHeLiuNing} asked how large the order must be for $W_{n,k-1,\lfloor k/2\rfloor-1}$ to be the unique $P_k$-free graph maximizing $D_p$. They proved that $n\ge10k$ suffices for all real $p\ge2$.
	
	\begin{theorem}\label{thm6}
		Let $n\ge k\ge4$, $\ell=k-1$, and $t=\lfloor k/2\rfloor-1$. Let $p\ge2$ be real. Let $q,r$ be the integers with $n=q\ell+r$ and $0\le r<\ell$, and let $Q_n=qK_\ell\cup K_r$, where $K_0$ is empty. Then
		$$
		\max_{\substack{|V(G)|=n\\ G\text{ is }P_k\text{-free}}} D_p(G)
		=\max\{D_p(Q_n),D_p(W_{n,\ell,t})\}.
		$$
		The extremal graphs are precisely the graphs on the right attaining the maximum. If $n\ge2k-1$, then $W_{n,\ell,t}$ is the unique extremal graph. For $k=5$ and $p=2$, the least threshold for uniqueness is $2k-1$.
	\end{theorem}
	
	\begin{proof}
		Let $G$ be extremal. Write $g(a)=D_p(K_a)$ for $a\ge0$ and $F_s(m)=D_p(W_{m,\ell,s})$ for $s\in\{1,t\}$ and $m\ge\ell$. The sequence $g(a)$ is strictly convex, and
		$$
		F_s(m)=s(m-1)^p+(\ell-2s)(\ell-s-1)^p+(m-\ell+s)s^p.
		$$
		By Corollary~\ref{cor6} with $d=1$, every component of order $m>\ell$ is $W_{m,\ell,1}$ or $W_{m,\ell,t}$ up to isomorphism. If $t>1$, then $F_t(m)/t>(m-1)^p+m-\ell+1$. Since $p\ge2$, $\ell(\ell-2)<(\ell-1)^2$, and $\ell\le2t+2$, we also have
		$$
		\frac{(\ell-2)^{p+1}}{g(\ell)}
		<\left(\frac{\ell-2}{\ell}\right)^2
		\le\left(\frac{t}{t+1}\right)^2
		\le1-\frac1t.
		$$
		Therefore $F_1(m)<F_t(m)/t+(1-1/t)g(\ell)$. One of $W_{m,\ell,t}$ and $K_\ell\cup(m-\ell)K_1$ gives a better replacement for $W_{m,\ell,1}$. Thus every component of order $m>\ell$ is $W_{m,\ell,t}$, including when $t=1$.
		
		If every component has at most $\ell$ vertices, each is a clique by extremality. For two cliques of orders $1\le a\le b<\ell$, replacing their orders by $a-1$ and $b+1$ increases the sum by strict convexity of $g$. Hence $G\cong Q_n$ in this case.
		
		If two components have orders $a,b>\ell$, the strict convexity of $F_t$ and $F_t(\ell)\le g(\ell)$ give
		$$
		F_t(a)+F_t(b)<g(\ell)+F_t(a+b-\ell).
		$$
		Replacing the two components by $K_\ell\cup W_{a+b-\ell,\ell,t}$ increases the sum. Thus there is at most one component of order $m>\ell$. For $m>\ell$ we have
		$$
		F_t(m+1)-F_t(m)
		=t\bigl(m^p-(m-1)^p\bigr)+t^p
		>t(2m-1)(m-1)^{p-2}\ge(\ell-1)^p.
		$$
		Here the last bound uses $m\ge\ell+1$ and $t(2\ell+1)\ge(\ell-1)^2$. Each vertex outside the large component has degree at most $\ell-1$. Absorbing all such vertices into it therefore increases the sum whenever such vertices exist. Hence $G\cong W_{n,\ell,t}$ in this case. Both candidates are $P_k$-free, proving the maximum and equality cases.
		
		Now let $n\ge2\ell+1$ and consider the $a$ largest degrees of $W_{n,\ell,t}$, where $a=2\ell$ if $n=2\ell+1$ and $a=n$ otherwise. Then $D_p(Q_n)\le a(\ell-1)^p$, since $Q_{2\ell+1}=2K_\ell\cup K_1$. Also $(n-1)^2\ge2\ell a$, so the $t$ universal vertices contribute at least $2t\ell a$ to the sum of squares of the chosen degrees. If $\ell=2t+1$, then $2t\ell>(\ell-1)^2$. If $\ell=2t+2$, then $2t\ell=(\ell-1)^2-1$. In this case the other $a-t$ degrees are at least $t$, with two equal to $t+1$, so their squares sum to at least $(a-t)t^2+4t+2>a$. In both cases the mean square of the chosen degrees exceeds $(\ell-1)^2$. By the power mean inequality, $D_p(W_{n,\ell,t})>a(\ell-1)^p\ge D_p(Q_n)$.
		
		For $k=5$, $p=2$, and $n=8$, we have $D_2(2K_4)=72>62=D_2(W_{8,4,1})$. Thus the least threshold in this case is $9=2k-1$.
	\end{proof}
	
	For $n<k$, the complete graph is the unique maximizer. Let $\ell,t,Q_n$ be as in Theorem~\ref{thm6}. For fixed $k\ge4$ and $p\ge2$, let $M(k,p)$ denote the least integer $N\ge k$ such that $W_{n,\ell,t}$ is the unique maximizer of $D_p$ among $n$-vertex $P_k$-free graphs for every $n\ge N$. Then
	$$
	M(k,p)=1+\max\bigl(\{\ell\}\cup
	\{n\in\{k,\ldots,2\ell\}:D_p(Q_n)\ge D_p(W_{n,\ell,t})\}\bigr).
	$$

	\subsection{Star counts}
	
	For an integer $r\ge2$, let $S_r(G)=\sum_{v\in V(G)}\binom{d_G(v)}r$ denote the number of copies of $K_{1,r}$. Each subgraph is counted once by its center and its leaves. This is weakly feasible by Proposition~\ref{prop2}, since the first differences of $f(j)=\binom{j}{r}$ are $\binom{j}{r-1}$. See also~\cite{AiLeiNingShi}. The bound is a specialization of the complete multipartite subgraph results of Liu and Zhang~\cite{LiuZhang}.
	
	\begin{corollary}\label{cor7}
		For $r\ge2$, let
		$$
		F(s)=s\binom{n-1}{r}+(n-\ell+s)\binom{s}{r}
		+(\ell-2s)\binom{\ell-s-1}{r},\qquad M=\max\{F(d),F(t)\}.
		$$
		Then $\max_{G\in\mathcal G}S_r(G)=M$. If $r>n-1$, every graph in $\mathcal G$ is extremal. If $2\le r\le n-1$, the extremal graphs are precisely the following.
		\begin{enumerate}[label=(\roman*)]
			\item $W_{n,\ell,s}$ for $s\in\{d,t\}$ with $F(s)=M$.
			\item $K_t\vee(n-t)K_1$ if $\ell=2t+2$, $r>t+1$, and $F(t)=M$.
		\end{enumerate}
	\end{corollary}
	
	\begin{proof}
		Corollary~\ref{cor6} with $f(j)=\binom{j}{r}$ gives the value formula. If $r>n-1$, the count is zero on all $n$-vertex graphs. Assume $2\le r\le n-1$. If $r>\ell-d-1$, then $F(s)=s\binom{n-1}{r}$ is strictly increasing. If $r\le\ell-d-1$ and $t\ge d+2$, the second difference at $d$ has a positive term $4\binom{\ell-d-2}{r-1}$ by the proof of Corollary~\ref{cor6}. Hence only endpoints maximize $F$.
		
		Let $G$ be extremal, and take the Kelmans sequence of Proposition~\ref{prop4} from $G$ to $G'\subseteq W_{n,\ell,q}$. Then $S_r(G')=F(q)=M$. Every edge incident with a universal vertex of $W_{n,\ell,q}$ lies in an $r$-star. If $q<t$ and $\ell-q-1<r$, then $F(q)=q\binom{n-1}{r}<F(t)$, a contradiction. Thus, when $q<t$ is maximizing, every edge of the remaining clique also lies in an $r$-star. Consequently $G'=W_{n,\ell,q}$, and the same edge count gives $G\cong W_{n,\ell,q}$ by Proposition~\ref{prop4}.
		
		When $q=t$ and $\ell=2t+1$, every edge is incident with a universal vertex. When $q=t$ and $\ell=2t+2$, the only edge with neither end universal is the edge in the remaining clique of order two. Its ends have degree $t+1$. Thus $G'=W_{n,\ell,t}$ unless $\ell=2t+2$, $r>t+1$, and the edge of that clique is absent in $G'$. If $G'=W_{n,\ell,t}$, Proposition~\ref{prop4} gives $G\cong W_{n,\ell,t}$. Otherwise $G'=K_t\vee(n-t)K_1$.
		
		To recover $G$ in this last case, we show that each $S_r$-preserving Kelmans operation preserves the number of universal vertices. Use the degree notation $(c+a,c+b)$ from Proposition~\ref{prop2}. If $a=0$ or $b=0$, the resulting graph is isomorphic to the original. For $a,b>0$, neither vertex was universal before the operation. If the recipient becomes universal, then $c+a+b=n-1$. The gain in the star count is the sum of the differences
		$$
		\binom{c+b+j}{r-1}-\binom{c+j}{r-1}\qquad(0\le j<a).
		$$
		All are nonnegative, and the final difference is $\binom{n-2}{r-1}-\binom{n-2-b}{r-1}>0$. This contradicts preservation of $S_r$. Thus $G$ and $G'$ have the same number $t$ of universal vertices. They also have the same size, so every edge of $G$ is incident with these vertices. Hence $G\cong K_t\vee(n-t)K_1$.
		
		Conversely, under the conditions in (ii), deleting the edge in the remaining clique of $W_{n,\ell,t}$ preserves the star count and gives $K_t\vee(n-t)K_1$. The degrees of its independent vertices are at least $d$, and the joining clique ensures the required connectivity. Thus it is admissible and extremal.
	\end{proof}
	
	For instance, in $\mathcal C_{n,2t+2,t}$ with $t\ge2$ and $r=t+2$, both $W_{n,2t+2,t}$ and $K_t\vee(n-t)K_1$ attain the positive maximum.
	
	\subsection{The second Zagreb index}
	
	The second Zagreb index is $M_2(G)=\sum_{uv\in E(G)}d_G(u)d_G(v)$~\cite{GutmanRuscicTrinajsticWilcox}. Das and Gutman~\cite{DasGutman} determined its extremal values among trees.
	
	\begin{proposition}\label{prop3}
		The second Zagreb index is feasible.
	\end{proposition}
	
	\begin{proof}
		Adding an edge contributes a positive product and can only increase the old contributions. For a Kelmans operation $u\to v$, let $A=N_G(u)\setminus N_G[v]$ and $B=N_G(v)\setminus N_G[u]$, with $a,b$ as in Proposition~\ref{prop2}. Contributions from common neighbors have unchanged sum. An edge to $z\in A$ gains $b\,d_G(z)$ after moving to $v$, and an edge to $z\in B$ gains $a\,d_G(z)$. The contribution of $uv$, if present, decreases by $ab$. Consequently,
		$$
		M_2(G[u\to v])-M_2(G)
		\ge b\sum_{z\in A}d_G(z)+a\sum_{z\in B}d_G(z)-ab
		\ge ab\ge0.
		$$
	\end{proof}
	
	\begin{corollary}\label{cor8}
		For $d\le s\le t$, let
		$$
		\begin{aligned}
			Z(s)={}&\binom{s}{2}(n-1)^2+s(\ell-2s)(n-1)(\ell-s-1)\\
			&+s^2(n-\ell+s)(n-1)+\binom{\ell-2s}{2}(\ell-s-1)^2.
		\end{aligned}
		$$
		Then $\max_{G\in\mathcal G}M_2(G)=\max\{Z(d),Z(t)\}$. Equality holds precisely for $W_{n,\ell,s}$ with $s\in\{d,t\}$ attaining that maximum.
	\end{corollary}
	
	\begin{proof}
		The four terms in $Z(s)$ count all edge types of $W_{n,\ell,s}$, so $Z(s)=M_2(W_{n,\ell,s})$. Using $\binom{x}{2}=x(x-1)/2$, we obtain
		$$
		\begin{aligned}
			Z''(s)={}&(n-2\ell+2s+1)^2+(n-\ell)\bigl(2(n-\ell)+14s-2\bigr)\\
			&+(7\ell-4)(\ell-1-2s)+20s^2>0
		\end{aligned}
		$$
		on $[d,t]$. Thus only endpoints can maximize $Z$, and Theorem~\ref{thm4} applies.
	\end{proof}
	
	\subsection{The largest matching root}
	
	Let $m_j(G)$ be the number of matchings of size $j$ and let $m_0(G)=1$. The matching polynomial of an $n$-vertex graph $G$ is
	$$
	\mu(G,x)=\sum_{j=0}^{\lfloor n/2\rfloor}(-1)^j m_j(G)x^{n-2j}.
	$$
	It has only real roots~\cite{HeilmannLieb}. Let $\tau(G)$ be its largest root, taking $\tau(G)=0$ for the graph with no vertices. For forests the matching polynomial equals the characteristic polynomial of the adjacency matrix~\cite{Godsil}.
	
	\begin{corollary}\label{cor9}
		The parameter $\tau$ is feasible. Its maximum over $\mathcal G$ is $\max_{d\le s\le t}\tau(W_{n,\ell,s})$, and the extremal graphs are precisely the canonical graphs attaining this value.
	\end{corollary}
	
	\begin{proof}
		A connected graph with at least one edge has a strictly larger matching root than any of its proper subgraphs~\cite{GutmanMatching,ChenLiLian}. Also, Csikv\'ari~\cite{Csikvari} showed that a Kelmans operation cannot decrease $\tau$. These facts give feasibility, so the conclusion follows from Theorem~\ref{thm4}.
	\end{proof}
	
	\subsection{Further parameters}
	
	For reasons of space, we briefly discuss several more examples of weakly feasible parameters. 
	
	Let $I_G(x)=\sum_{j\ge0}i_j(G)x^j$, where $i_j(G)$ counts independent sets of size $j$. The largest real zero of $I_G$, with value zero for the graph with no vertices, is weakly feasible. Indeed, Csikv\'ari~\cite[Proposition~5.6 and Theorem~5.8]{Csikvari} showed that the smallest positive zero of $I_G(-x)$ is nonincreasing under edge additions and Kelmans operations. 
	
	The second multiplicative Zagreb index $\prod_{uv\in E(G)}d_G(u)d_G(v)$ is weakly feasible by Proposition~\ref{prop2}, since its logarithm is the convex degree sum for $f(j)=j\log j$ with $f(0)=0$.
	
	The maximum number of edges induced by a set of any fixed size is nondecreasing under a Kelmans operation $u\to v$. For a set containing both $u,v$, the induced edge count is unchanged. For a set containing just $u$, replacing $u$ by $v$ gives at least as many induced edges. A set avoiding $u$ retains all its induced edges. This observation gives weak feasibility of the maximum average degree, fractional arboricity, and arboricity. The first two maximize $2e(G[X])/|X|$ and $e(G[X])/(|X|-1)$, respectively, over sets for which the denominators are positive, with maximum zero if there is no such set. Arboricity is the ceiling of fractional arboricity~\cite{NashWilliams}.
	
	The Sombor index $\sum_{uv\in E(G)}\sqrt{d_G(u)^2+d_G(v)^2}$ also satisfies (W1) and (W2). For (W2), use the degree pair $(c+a,c+b)$ from Proposition~\ref{prop2}. For each common neighbor $w$, convexity of $z\mapsto\sqrt{z^2+d_G(w)^2}$ shows that the combined contribution of its two incident edges is nondecreasing. Each edge to an exclusive neighbor has, after the operation, an end of degree $c+a+b$ in place of an end of degree $c+a$ or $c+b$. The squared contribution of $uv$, if present, increases by $2ab$.
	
	Finally, for $r\ge3$, the $r$-clique hypergraph of $G$ is the $r$-uniform hypergraph on $V(G)$ whose hyperedges are the vertex sets of the $r$-cliques of $G$. We call the spectral radius of its adjacency tensor the $r$-clique tensor spectral radius of $G$. It is the maximum of $r\sum_Q\prod_{w\in Q}x_w$ over nonnegative vectors satisfying $\sum_{w\in V(G)}x_w^r=1$, where $Q$ runs over the $r$-cliques of $G$~\cite{NikiforovAnalytic}. We set this radius to zero if $G$ has no vertices. Liu and Shan~\cite{LiuShan} determined the maximum $\mathcal{A}_{\alpha}$-spectral radius of the $r$-clique hypergraph over graphs of given order and bounded matching number, without assuming connectivity or a lower bound on the minimum degree. 
	
	To see that the $r$-clique tensor spectral radius is weakly feasible, take a maximizing vector for $G$ and consider a Kelmans operation $u\to v$. Swap the coordinates of $u$ and $v$ if necessary so that the larger one is assigned to $v$. The contributions of cliques containing both $u$ and $v$ or neither are unchanged. Group the cliques containing exactly one of $u$ and $v$ by their other $r-1$ vertices. If a group contains one clique before the operation, it contains a clique through $v$ afterwards, whose contribution is at least that of the original clique. If a group contains two cliques, both survive and their total contribution is unchanged. Thus the spectral radius cannot decrease. Adding an edge preserves all existing cliques, and any new vertex can be assigned weight zero. Hence the parameter is weakly feasible.
	\section{Proofs of the main theorems}\label{sec3}
	
	A vertex adjacent to every other vertex is called universal. For a graph $G$ and a new universal vertex $z$, write $G^+=K_1\vee G$. A path on $k$ vertices in $G$ gives a cycle on $k+1$ vertices through $z$. Conversely, a cycle of length at least $k+1$ in $G^+$ gives a path on at least $k$ vertices in $G$, by deleting $z$ if it lies on the cycle or deleting a cycle edge otherwise. Hence
	\begin{equation}\label{eq7}
		G\text{ is }P_k\text{-free}\quad\Longleftrightarrow\quad c(G^+)<k+1.
	\end{equation}
	
	\begin{lemma}\label{lem1}
		Let $V(G)=T\mathbin{\dot\cup}\{u_1,\ldots,u_a\}$, where $|T|>q\ge1$, and suppose that
		\begin{equation}\label{eq8}
			d_{G[T\cup\{u_1,\ldots,u_i\}]}(u_i)\le q\qquad(1\le i\le a).
		\end{equation}
		For any $q$-subset $B$ of $T$, let $W=K_q\vee(aK_1\cup K_{|T|-q})$ on $V(G)$, with joining clique $B$ and independent part $\{u_1,\ldots,u_a\}$. A sequence of Kelmans operations transforms $G$ into a spanning subgraph of $W$. Also
		\begin{equation}\label{eq9}
			e(G)\le \binom{|T|}{2}+qa=e(W),
		\end{equation}
		with equality if and only if $T$ induces a clique and every inequality in \eqref{eq8} is an equality. If $G$ is connected, it also admits a connected compression to $W$.
	\end{lemma}
	
	\begin{proof}
		We use the two stages of the Kelmans procedures of Liu, Ning, and Wang~\cite[Algorithms~1 and 2]{LiuNingWang}. For the connected compression, first complete $T$ to a clique. This preserves connectivity and \eqref{eq8}. For the sequence using only Kelmans operations, start with $G$.
		
		Write $S=\{u_1,\ldots,u_a\}$. Process $u_1,\ldots,u_a$ in order. At stage $i$, all edges inside $S$ incident with earlier vertices have been removed. For an edge $u_i u_j$ with $j>i$, choose $x\in T\setminus N(u_j)$, which exists by the current bound \eqref{eq8}. Apply $u_i\to x$. In the connected compression, first add $u_ix$ if $u_i$ has no neighbor in $T$. In that case the left side of \eqref{eq8} for $u_i$ rises from zero to one. The operation moves $u_i u_j$ and creates no edge inside $S$. For each later vertex affected, the operation replaces its earlier neighbor $u_i$ by $x$. The left side for $u_i$ can only decrease under the operation. Thus \eqref{eq8} holds throughout. In the connected compression, $u_i$ retains its neighbors in $T$ and remains connected to $x$ through $T$, so each moved edge has its former ends in the same component. Repeat until $S$ is independent. Each vertex of $S$ then has at most $q$ neighbors in $T$.
		
		If a vertex $u\in S$ has a neighbor $x\in T\setminus B$, it has a nonneighbor $b\in B$. Apply $x\to b$. This preserves all degrees in $S$ and decreases the number of edges from $S$ to $T\setminus B$. In the connected compression, $T$ remains a clique, so the retained edge $xb$ preserves connectivity. After this stage, the graph is a spanning subgraph of $W$. For the connected compression, add the missing edges between $S$ and $B$ to obtain $W$.
		
		Finally, every edge of $G$ is counted either in $G[T]$ or at its later end in the sum
		$$
		e(G)=e(G[T])+\sum_{i=1}^a d_{G[T\cup\{u_1,\ldots,u_i\}]}(u_i).
		$$
		This proves \eqref{eq9} and its equality condition.
	\end{proof}
	
	For an integer $q\ge0$, a \emph{$q$-disintegration} repeatedly deletes a vertex of current degree at most $q$. Write $H(G;q)$ for the graph left when no such vertex remains~\cite{Kopylov}. An induced subgraph of minimum degree at least $q+1$ survives every deletion order, since none of its vertices can be the first one deleted. Thus $H(G;q)$ is unique, and $H(G;t)\subseteq H(G;q)$ for $q\le t$. With $T=V(H(G;q))$, the reverse of a deletion order outside $T$ satisfies \eqref{eq8}. When $H(G;q)$ is empty, we may take the first vertices of a reverse deletion order as $T$.
	
	\begin{lemma}\label{lem2}
		Let $G$ be an edge-maximal graph in $\Cclass$, with the parameters in Definition~\ref{def2}\ref{case1}. Then there are $q\in[d,t]$ and a partition as in Lemma~\ref{lem1} satisfying \eqref{eq8} with $|T|=k-q$. If $H(G;t)$ is nonempty, we can take $T=V(H(G;t))$. If it is empty, we can take $q=t$ and take $T$ to be the first $k-t$ vertices of any reverse $t$-deletion order.
	\end{lemma}
	
	\begin{proof}
		We use the core argument of Kopylov~\cite{Kopylov} and Ning and Peng~\cite[Theorem~3.3]{NingPeng}. For a path $P$ and a vertex $x$, write $d_P(x)=|N_G(x)\cap V(P)|$. Kopylov's path lemma states that if $P$ has ends $x,y$ in a $2$-connected graph, then the graph has a cycle of length at least $\min\{|V(P)|,d_P(x)+d_P(y)\}$.
		
		By edge-maximality, every nonedge $xy$ is the pair of ends of a path with at least $k$ vertices. Set $H=H(G;t)$. If $H$ is empty, the asserted partition follows from the reverse deletion order.
		
		Suppose $H$ is nonempty. If $H$ has nonadjacent vertices, take a longest path $P$ with nonadjacent ends $x,y$ in $H$. A vertex of $N_H(x)$ outside $P$ either forms a forbidden cycle with $P$, if adjacent to $y$, or extends $P$ to a longer path with nonadjacent ends in $H$. Thus $N_H(x)\subseteq V(P)$, and similarly for $y$. Now $d_P(x)+d_P(y)\ge2(t+1)\ge k$, contrary to Kopylov's path lemma.
		
		Hence $H$ is a clique of order $r\ge t+2$. It is a maximum clique, since every larger clique survives the $t$-disintegration. Also $r\le k-2$. Indeed, $c(G)<k$ gives $r\le k-1$. If $r=k-1$, a component of $G-V(H)$ has two distinct neighbors in $H$ by $2$-connectivity. A path between them through the component and a spanning path in $H$ between the same ends form a cycle of length at least $k$.
		
		Let $q=k-r$, so $2\le q\le t$. We claim that $H'=H(G;q)$ equals $H$. If $H'\supsetneq H$, choose a longest path $P$ with nonadjacent ends $x\in V(H)$ and $y\in V(H')\setminus V(H)$. Such ends exist since $H$ is a maximum clique. As above, $P$ contains $N_H(x)$. A vertex $w\in N_{H'}(y)$ outside $P$ either forms a forbidden cycle with $P$, if adjacent to $x$, or extends $P$ at $y$. In the latter case $w\notin V(H)$ since $H$ is a clique, so the extended path has the required type of ends. Thus $N_{H'}(y)\subseteq V(P)$. Now
		$$
		d_P(x)+d_P(y)\ge (r-1)+(q+1)=k,
		$$
		again a contradiction. This proves the claim. The first step of the $q$-disintegration deletes a vertex of degree at most $q$, so $d\le q$. Reverse that deletion order outside $T=V(H)$.
	\end{proof}
	
	The following lemma shows that equality in the edge bound for the cycle problem forces $G\cong W_{n,k,q}$.

	\begin{lemma}\label{lem3}
		Let $2\le q\le \lfloor(k-1)/2\rfloor$ and let $V(G)=T\mathbin{\dot\cup}\{u_1,\ldots,u_a\}$, where $T$ induces $K_{k-q}$ and $a\ge q$. Suppose that every inequality in \eqref{eq8} is an equality. If $c(G)<k$, then $\{u_1,\ldots,u_a\}$ is independent and all its vertices have the same $q$ neighbors in $T$.
	\end{lemma}
	
	\begin{proof}
		Adding a vertex with at least $q$ neighbors to a $q$-connected graph preserves $q$-connectivity. We first consider a set $U$ of $q$ vertices outside $T$ that can be added to $T$ in order, each with exactly $q$ neighbors among the vertices already present. Then $F=G[T\cup U]$ is $q$-connected and has order $k$. As $\alpha(F)\le q+1$ and $F$ has no Hamilton cycle, the Chv\'atal--Erd\H{o}s theorem~\cite{ChvatalErdos} gives $\alpha(F)=q+1$. Such an independent set contains $U$, so $U$ is independent and every vertex in $U$ has exactly $q$ neighbors in $T$.
		
		Let $B$ be the union of those neighborhoods. If $|B|\ge q+1$, every missing edge between $U$ and $B$ has end-degree sum at least $q+(k-q)=k$ in $F$. Indeed, each vertex of $B$ has a neighbor in $U$ in addition to all its neighbors in the clique $T$. The Bondy--Chv\'atal closure theorem~\cite{BondyChvatal} allows us to add all these edges while preserving non-Hamiltonicity. Now choose $q+1$ distinct vertices in $B$, alternate them with the $q$ vertices of $U$, and return to the starting vertex through the rest of $T$. This is a Hamilton cycle, a contradiction. Thus $|B|=q$ and every vertex of $U$ has neighborhood $B$ in $T$.
		
		Apply this argument to the first $q$ vertices. Suppose inductively that $u_1,\ldots,u_{i-1}$ are independent with the same neighborhood $B$ in $T$, where $i>q$. Write $u=u_i$. If all $q$ earlier neighbors of $u$ are outside $T$, denote them by $y_1,\ldots,y_q$, and write $B=\{b_1,\ldots,b_q\}$. Choose $k-2q-1$ distinct vertices $c_1,\ldots,c_{k-2q-1}$ in $T\setminus B$. Then
		$$
		u\, y_1 b_1 \cdots y_{q-1}b_{q-1}\,c_1\cdots c_{k-2q-1}\,b_q y_q\,u
		$$
		is a cycle of length $k$, where the sequence of $c_j$ is empty when $k=2q+1$. Hence $u$ has at most $q-1$ earlier neighbors outside $T$. Take $q-1$ previous vertices including all these neighbors. The chosen vertices followed by $u$ constitute a set $U$ of the type considered above. They are therefore independent with a common neighborhood in $T$, which equals $B$ since $q-1\ge1$. The induction proves the result.
	\end{proof}
	
	\begin{proposition}\label{prop4}
		For every $G\in\mathcal G$ with $\mathcal G$ as in Definition~\ref{def2}, there are $q\in[d,t]$ and a partition as in Lemma~\ref{lem1} satisfying \eqref{eq8} with $|T|=\ell-q$. In particular, Kelmans operations transform $G$ into a spanning subgraph of $W=W_{n,\ell,q}$. If $e(G)=e(W)$, then $G\cong W$. In the cycle and path cases there is also a connected compression to $W$.
	\end{proposition}
	
	\begin{proof}
		For the cycle case, add edges within $\Cclass$ until the graph is edge-maximal and apply Lemma~\ref{lem2}. The resulting partition satisfies \eqref{eq8} in the original graph as well.
		
		For the path case, first take an edge-maximal supergraph $\widehat G$ of $G$ in $\Pclass$. The graph $\widehat G^+=K_1\vee\widehat G$ has minimum degree at least $d+1$. It is $2$-connected, since deleting the new vertex $z$ leaves $\widehat G$ connected and deleting any other single vertex leaves $z$ universal. By \eqref{eq7}, it is edge-maximal in $\mathcal C_{n+1,k+1,d+1}$. Apply Lemma~\ref{lem2} with parameters $n+1,k+1,d+1$, obtaining an integer $Q$ and a set $T'$ of size $k+1-Q$. We can take $z\in T'$. If $H(\widehat G^+;\lfloor k/2\rfloor)$ is nonempty, it contains $z$, since adjoining $z$ would otherwise give a larger surviving subgraph. If it is empty, keep $z$ last in the deletion order. Whenever $z$ can be deleted and another vertex remains, that other vertex has degree at most the degree of $z$ and can be deleted first. Removing $z$ from $T'$ gives $T$ of size $k-1-q$, where $q=Q-1$, and lowers every earlier-neighbor count by one. This partition satisfies \eqref{eq8} in $G$.
		
		For the matching case, as in Ai, Lei, Ning, and Shi~\cite{AiLeiNingShi}, first take the $(2m+1)$-closure $Q$ of $G$ by repeatedly joining nonadjacent vertices whose degree sum is at least $2m+1$. Each addition preserves the matching bound by the matching form of the Bondy--Chv\'atal closure theorem~\cite{BondyChvatal}. Indeed, if adding $xy$ creates a matching of size $m+1$ in a graph with matching number at most $m$, its other $m$ edges form a matching $M$ in the original graph. A neighbor of $x$ or $y$ outside $V(M)$ would extend $M$. Each edge of $M$ receives at most two edges from $\{x,y\}$, since three such edges would allow us to replace that edge by two disjoint edges. Thus $d(x)+d(y)\le2m$ before the addition.
		
		If $H(Q;m)$ is empty, put $q=m$ and take the first $m+1$ vertices of a reverse $m$-deletion order as $T$. The remaining vertices satisfy \eqref{eq8} in $Q$ and hence in $G$.
		
		Otherwise, let $T=V(H(Q;m))$ and $r=|T|$. The vertices in $T$ have degree at least $m+1$ in $Q$, so closure makes $T$ a clique. We have $m+2\le r\le2m+1$, since $\nu(Q)\le m$. Every $x\in V(Q)\setminus T$ has a nonneighbor $y$ in $T$. Otherwise $T\cup\{x\}$ would induce a larger clique surviving the $m$-disintegration. By closure and $d_Q(y)\ge r-1$,
		$$
		d_Q(x)\le 2m-d_Q(y)\le 2m+1-r.
		$$
		Put $q=2m+1-r$. Since $r<n$ and $\delta(Q)\ge d$, we have $d\le q\le m-1$. Any order of the vertices outside $T$ satisfies \eqref{eq8} for $G$.
		
		In both cases, $|T|=\ell-q$ and the ordered partition satisfies \eqref{eq8}.
		
		Apply Lemma~\ref{lem1} to the partition obtained in each case. This gives the claimed operations. Suppose that $e(G)=e(W)$. Then $T$ induces a clique and every inequality in \eqref{eq8} is an equality. In the cycle case, $a=n-\ell+q\ge q$, so Lemma~\ref{lem3} gives $G\cong W$.
		
		In the path and matching cases, we have $a\ge q+1$ and $G$ is $P_{\ell+1}$-free. For the matching case, this follows because a path on $\ell+1=2m+2$ vertices contains a matching of size $m+1$. Let $z$ be the new universal vertex of $G^+$. By \eqref{eq7}, we have $c(G^+)<\ell+2$. The set $T\cup\{z\}$ induces a clique of order $(\ell+2)-(q+1)$, and each $u_i$ has exactly $q+1$ earlier neighbors in the enlarged partition. Since $2\le q+1\le\lfloor(\ell+1)/2\rfloor$, we may apply Lemma~\ref{lem3} with $\ell+2$ and $q+1$ in place of $k$ and $q$. The vertices outside $T\cup\{z\}$ are independent and have the same $q+1$ neighbors in that clique, including $z$. Deleting $z$ gives $G\cong W$.
	\end{proof}
	
	\begin{proof}[Proof of Theorem~\ref{thm5}]
		We first verify that $W_{n,\ell,s}\in\mathcal G$ for every $d\le s\le t$. The three parts in \eqref{eq1} have degrees $n-1$, $s$, and $\ell-s-1$, respectively, so the minimum degree is $s$. The joining clique consists of universal vertices.
		
		In the cycle case, $s\ge2$ gives $2$-connectivity. A cycle avoiding the remaining clique $K_{k-2s}$ has at most $2s$ vertices, since the independent vertices on the cycle alternate with or are separated by vertices of the joining clique. A cycle meeting both cliques contains at most $s-1$ independent vertices, since at least two of the cycle edges at the joining clique go to the remaining clique. It therefore has at most $s-1+s+(k-2s)=k-1$ vertices. A cycle avoiding the joining clique lies in the remaining clique. A cycle of order $k-1$ alternates $s-1$ independent vertices with the $s$ joining vertices and then returns to its starting vertex through all vertices of the remaining clique.
		
		In the path case, adding a universal vertex to $W_{n,k-1,s}$ gives $W_{n+1,k+1,s+1}$. The cycle case and \eqref{eq7} give the upper bound. A path of order $k-1$ starts at an independent vertex, alternates $s$ independent vertices with the $s$ joining vertices, and then uses the entire remaining clique.
		
		In the matching case, a matching has at most $s$ edges incident with the joining clique and at most $m-s$ edges inside the remaining clique. These bounds are attained simultaneously by matching the joining vertices to independent vertices and taking a maximum matching in $K_{2m+1-2s}$.
		
		For $G\in\mathcal G$, Proposition~\ref{prop4} gives a sequence of Kelmans operations to a spanning subgraph $G'$ of $W=W_{n,\ell,q}$. By weak feasibility and the connectivity of $W$,
		\begin{equation}\label{eq10}
			\Phi(G)\le\Phi(G')\le\Phi(W).
		\end{equation}
		Since every candidate belongs to $\mathcal G$, \eqref{eq3} follows.
		
		For equality in the cycle and path cases, take the connected compression of Proposition~\ref{prop4}. In the matching case use the Kelmans sequence to $G'$ followed by completion to $W$. Every step is nondecreasing for $\Phi$. If $G$ is extremal, the terminal graph is maximizing and all steps preserve $\Phi$. Conversely, a $\Phi$-preserving sequence to a maximizing canonical graph implies equality in \eqref{eq3}.
	\end{proof}
	
	\begin{proof}[Proof of Theorem~\ref{thm4}]
		Since every feasible parameter is weakly feasible, the maximum follows from Theorem~\ref{thm5}. Let $G$ be extremal, and choose $G'$ and $W$ as in \eqref{eq10}. Both inequalities are equalities. Strict increase under a nonempty edge addition to obtain $W$ gives $G'=W$. Kelmans operations preserve the size, so $e(G)=e(W)$ and Proposition~\ref{prop4} gives $G\cong W$. Conversely, every maximizing canonical graph is extremal.
	\end{proof}

	\begin{remark}
		The same method gives sharp bounds when the minimum degree is exactly $d$. For brevity, we state the result in terms of the candidate graphs. In each of the three cases, the maximum of a weakly feasible parameter is the largest of its values on the graphs obtained from $W_{n,\ell,s}$ with $d\le s\le t$ by deleting $s-d$ edges incident with one vertex of the independent part. The argument places a vertex of degree $d$ last in the order and preserves its degree during the Kelmans operations and the final edge addition.
	\end{remark}
	\noindent \textbf{Conflict~of~interest}:
	The authors declare that they have no known competing financial interests or personal relationships that could have appeared to influence the work reported in this paper.
	
	\noindent \textbf{Data~availability}:
	Data sharing is not applicable to this paper as no datasets were generated or analyzed during the current study.

	\noindent \textbf{AI~usage}:
	The authors used ChatGPT (OpenAI) to assist with language editing and the refinement of the presentation of the manuscript. The authors carefully reviewed and revised all AI-assisted text and take full responsibility for the content of the manuscript.
	
	\setlength{\bibsep}{4pt}

\end{document}